\documentclass[10pt]{amsart}
\usepackage{amsmath}
\usepackage{amssymb,amscd}
\usepackage{graphicx}
\usepackage{mathdots}
\usepackage{mathrsfs} 
\usepackage{graphicx}
\usepackage{bbm} 
\usepackage{microtype} 

\usepackage{colonequals} 
\usepackage{mathtools}

\usepackage{tikz,tkz-euclide}
\usepackage{tikz-cd}
\usetikzlibrary{arrows}
\usepackage{tikz-3dplot}

\usepackage{color}\definecolor{darkblue}{rgb}{0,0.1,.5}
\usepackage[colorlinks=true,linkcolor=darkblue, urlcolor=darkblue, citecolor=darkblue]{hyperref}
\usepackage{cleveref}

\usepackage{xcolor}

\theoremstyle{plain}
\newtheorem{theorem}{Theorem}[section]
\newtheorem{lemma}[theorem]{Lemma}

\newtheorem{corollary}[theorem]{Corollary}

\newtheorem{problem}[theorem]{Problem}

\theoremstyle{definition}

\newtheorem{construction}[theorem]{Construction}

\theoremstyle{remark}
\newtheorem*{remark}{Remark}

\numberwithin{equation}{section}

\def \begineq{\begin{equation}}
\def \endeq{\end{equation}}

\def \bb{\mathbb}

\def \R{{\bb{R}}}

\def \H{{\mathcal{H}}}

\def\Bier{\mathrm{Bier}}

\newcommand{\link}{\mathrm{link}}

\newcommand{\rsets}{\binom{R}{r}}

\def \sK{\mathcal K}

\DeclareMathAlphabet{\mathbbmsl}{U}{bbm}{m}{sl}

\makeatletter
\@namedef{subjclassname@2020}{%
  \textup{2020} Mathematics Subject Classification}
\makeatother

\title[An explicit example of a nonpolytopal Bier sphere]{An explicit example of a nonpolytopal Bier sphere}

\author[Ferents]{Arina Ferents}
\address{Moscow Institute of Physics and Technology (MIPT), Moscow, Russia}
\email{arinaferents@gmail.com}

\author[Limonchenko]{Ivan Limonchenko}
\address{Mathematical Institute of the Serbian Academy of Sciences
and Arts (MI SASA), Belgrade, Serbia}
\email{ivan.limoncenko@turing.mi.sanu.ac.rs}



\begin{document}

\begin{abstract}
A Bier sphere over an abstract simplicial complex different from a full simplex is a deleted join of this complex and its combinatorial Alexander dual complex. Almost all Bier spheres are nonpolytopal, although no explicit example was known. We solve this problem by introducing a general construction, which leads to an infinite family of simplicial complexes whose Bier spheres are nonpolytopal. 
\end{abstract}

\maketitle

\section{Introduction}
Recall that an (abstract) simplicial complex $K$ on $[m]$, where $m$ is a positive integer and $[m]=\{1,2,\ldots,m\}$, is a nonempty subset of $2^{[m]}$ such that if $I\in K$ and $J\subseteq I$, then $J\in K$. Elements of $K$ are called its faces, or simplices; one-element faces of $K$ are its vertices, while one-element non-faces of $K$ are its ghost vertices. The dimension of $K$ is one less than the maximal cardinality of its simplex. We say that a simplicial complex $K$ is a simplicial $d$-sphere if its geometric realization $|K|$ is homeomorphic to the unit sphere $S^d\subset\R^{d+1}$.

In this paper, we are interested in a particular class of simplicial spheres introduced in 1992 by Thomas Bier. Let $m\geq 2$ and $K$ be a simplicial complex on $[m]$ different from the full simplex $2^{[m]}$. Consider a disjoint copy $[m]'$ of $[m]$ and write $I'=\{i'\mid i\in I\}$ for each subset $I\subseteq [m]$. Then
\begin{equation}\label{eq:bier}
 \sigma\sqcup\tau'\in\Bier(K)
 \quad\Longleftrightarrow\quad
 \sigma\cap\tau=\varnothing,\quad
 \sigma\in K,\quad [m]\setminus\tau\notin K
\end{equation}
defines a simplicial complex on $[m]\sqcup [m]'$. The last condition means that $\tau'$ belongs to the simplicial complex $K^\vee$ on $[m]'$, the (combinatorial) Alexander dual of $K$. We also set $\Bier(K)=\{\varnothing\}$ when $m=1$.

It turns out that $\Bier(K)$ is a simplicial sphere of dimension $m-2$, whose number of vertices varies between $m$ and $2m$, see~\cite{Matousek, BPSZ}. Moreover, all Bier spheres are PL~\cite{dL} and even starshaped~\cite{JTZ}. The original definition~\eqref{eq:bier} was later generalized to multicomplexes~\cite{Murai} (Murai spheres) and posets~\cite{BPSZ} (Bier posets). 

On the other hand, it was pointed out in~\cite[{\S}5.6]{Matousek} that almost all Bier spheres are
nonpolytopal as $m\to\infty$, see also~\cite[{\S}6.1]{BPSZ}; a polytopal sphere is isomorphic to the boundary of a simplicial polytope. Although certain classes of Bier spheres are known to be polytopal~\cite{HK,Zivaljevic21, LTZ,TZJ}, no explicit example of a nonpolytopal Bier sphere has been constructed so far, see~\cite[Problem~1.5]{TZJ}, \cite[Problem~4.7]{LS},
\cite[Problem~5.3]{HY}. A similar situation is observed for Murai spheres: polytopality of flag and neighborly Murai spheres was established~\cite{LZ, LV2026}, but no explicit example of a nonpolytopal Murai sphere has been constructed so far, see~\cite[Problem~5.6]{LVMurai}.

Our paper is devoted to solving this problem. In Construction~\ref{mainconstr}, we introduce a simplicial complex $K_{m,r}$ on the set $[m]\sqcup \binom{[m]}{r}$ for each pair of positive integers $m\geq 4$ and $2\le r\le m-2$. Our main result, Theorem~\ref{thm:main}, states that $\Bier(K_{17,8})$ is a nonpolytopal sphere. The idea of the proof is based on the argument in~\cite[\S5.6]{Matousek} and Lemma~\ref{lem:link}: we identify a distinguished family of links in $\Bier(K_{m,\lfloor m/2\rfloor})$, all having dimension $m-2$ and $2m$ vertices, such that the number of combinatorially different links in this family is greater than the number of combinatorially different polytopal spheres having dimension $m-2$ and $2m$ vertices as soon as $m\geq 17$.

A related local obstruction was used in~\cite[Section 4]{BilleraNevo}, where a nonpolytopal nonsimplicial Bier poset was constructed. 

Note that the nonpolytopal sphere $\Bier(K_{17,8})$ has dimension $24325$ and $48654$ vertices: the dimensionality reduction problem arises naturally. All Bier spheres with at most $11$ vertices were shown to be polytopal in~\cite[Theorem~1.4]{TZJ}. Recently, this bound was extended to
$12$, see~\cite[Theorem~1.4]{HY}. Since a Bier sphere of dimension $d$ has at most $2d+4$ vertices, this result covers all Bier spheres up to dimension four. Thus, in dimension five, a nonpolytopal Bier sphere would have either $13$ vertices (one ghost vertex), or all $14$ vertices.

\subsection*{Acknowledgements} The authors are grateful to Taras Panov, Ale\v{s} Vavpeti\v{c}, and Rade \v{Z}ivaljevi\'c for various fruitful discussions, valuable comments and suggestions. The second author was supported by the Serbian Ministry of Science, Technological Development and Innovation through the Mathematical Institute of the Serbian Academy of Sciences and Arts.

\section{Main construction and applications}

In this section, we introduce a simplicial complex such that its Bier sphere is nonpolytopal and then discuss some applications. 
We start with the following general construction.

\begin{construction}\label{mainconstr}
Let $m\geq 4, 2\le r\le m-2$ be positive integers, and let us define a new label $y_T$ for each $r$-element subset $T$ in $R$, where $R=[m]$. Denote by $Y$ the set
of these labels and set $V=R\sqcup Y$. Finally, consider a set
\begin{equation}\label{eq:U}
  K_{m,r}=\bigl\{X\subseteq V \bigm|
    |X\cap R|\le r \text{ and }
    T\sqcup\{y_T\}\nsubseteq X \text{ for every }T\in\tbinom{R}{r}
  \bigr\}.
\end{equation}

Observe that both conditions pass to subsets, and $\varnothing\in K_{m,r}$
while $R\notin K_{m,r}$. Therefore, $K_{m,r}$ is a simplicial complex on $V$, which is different from the full simplex $\Delta_V$.
\end{construction}

Thus, the Bier sphere $\Bier(K_{m,r})$ is defined on the set $V\sqcup V'$. For each family $\H\subseteq\rsets$ of $r$-element subsets in $R$, we introduce a face $F_\H$ of this Bier sphere as follows:
\[
F_{\mathcal H}=\{y'_T\mid T\in\mathcal H\}\sqcup\{y_T\mid T\notin\H\}=A_{\mathcal H}\sqcup(Y\setminus A_{\mathcal H})'\in \Bier(K_{m,r}),\text{ where }A_\H=\{y_T\mid T\in\rsets\setminus\mathcal H\}.
\]

Now, for each family $\H\subseteq\rsets$ of $r$-element subsets in $R$, we define a set
$$
K_\H=\{S\subseteq R\mid |S|<r\}\sqcup\H.
$$
It is easy to see that $K_\H$ is a simplicial complex on $R$, which is different from the full simplex $\Delta_R$. Thus, the Bier sphere $\Bier(K_\H)$ is defined on the set $R\sqcup R'$.
It turns out that this sphere serves as a link of the face $F_\H$ in $\Bier(K_{m,r})$, as the next lemma shows.

\begin{lemma}\label{lem:link}
For every subfamily $\mathcal H\subseteq\rsets$, we have the following equal simplicial complexes on $R\sqcup R'$:
\[
  \link_{\Bier(K_{m,r})}(F_{\H})=\Bier(K_{\H}).
\]
\end{lemma}
\begin{proof}
By the definition of $F_\H$, for each $T\in\rsets$, we have $y_T\in F_\H$ or $y'_T\in F_\H$, and hence $\link_{\Bier(K_{m,r})}(F_{\H})$ is a simplicial complex on $R\sqcup R'$.
Therefore, it remains to check the desired equality of simplicial complexes for all the sets of the form 
$$
\sigma\sqcup\tau'\in \Bier(K_{m,r})\text{ with }\sigma, \tau\subseteq R.
$$
Due to~\eqref{eq:U}, it means that $|\sigma|\le r$, $\sigma\cap\tau=\varnothing$, and $V\setminus\tau\notin K_{m,r}$. The latter condition is equivalent to $T\subseteq R\setminus\tau$ for some $T\in\rsets$. Thus, for the subsets $\sigma,\tau\subseteq R$, we have 
$$
\sigma\sqcup\tau'\in\Bier(K_{m,r})\quad\Longleftrightarrow\quad|\sigma|\le r,\, |\tau|\le m-r,\,\sigma\cap\tau=\varnothing.  
$$

Observe that the disjoint union 
$$
F_\H\sqcup (\sigma\sqcup\tau')=(A_\H\sqcup\sigma)\sqcup ((Y\setminus A_\H)\sqcup \tau)'\in\Bier(K_{m,r}).
$$
if and only if 
\begin{equation}\label{eq:link}
A_\H\sqcup\sigma\in K_{m,r}\qquad\text{and}\qquad A_{\mathcal H}\sqcup(R\setminus\tau)=V\setminus((Y\setminus A_\H)\sqcup \tau)\notin K_{m,r}.
\end{equation}

Take any $S\subseteq R$. If $|S|<r$, we can
adjoin $S$ to $A_{\mathcal H}$ and obtain $A_\H\sqcup S\in K_{m,r}$ due to~\eqref{eq:U}. If $|S|>r$,
then $|S\cap R|=|S|>r$ in~\eqref{eq:U}, which implies $A_\H\sqcup S\notin K_{m,r}$. For $|S|=r$, the only possible
obstruction is $S\sqcup\{y_S\}\subseteq A_\H\sqcup S$, and it occurs exactly when
$y_S\in A_\H$, which is equivalent to $S\notin\mathcal H$. 

Recall that the simplicial complex $K_{\mathcal H}$ on $R$ consists
of all subsets of $R$ of size less than $r$ together with the elements of $\mathcal H$. Thus,
for any subset $S\subseteq R$, we obtain:
\begin{equation}\label{eq:bit}
  A_{\H}\sqcup S\in K_{m,r}
  \quad\Longleftrightarrow\quad S\in K_{\mathcal H}.
\end{equation}

This shows that the conditions~\eqref{eq:link} are equivalent to
\[
  \sigma\in K_{\mathcal H}
  \qquad\text{and}\qquad
  R\setminus\tau\notin K_{\mathcal H},
\]
which is equivalent to $\sigma\sqcup\tau'\in\Bier(K_{\H})$, since $\sigma\cap\tau=\varnothing$.
\end{proof}

We are now ready to state and prove our main result.

\begin{theorem}\label{thm:main}
$\Bier(K_{17,8})$ is a nonpolytopal starshaped sphere of dimension
$24325$ with $48654$ vertices.
\end{theorem}

\begin{proof} 
By~\eqref{eq:U}, neither $K_{m,r}$ nor its combinatorial Alexander
dual $K^\vee_{m,r}$ has ghost vertices whenever $m\geq 4$ and
$2\leq r\leq m-2$. Therefore, if $d$ is the dimension of
$\Bier(K_{m,r})$, this sphere has $2d+4=2|V|$ vertices. For $m=17$
and $r=8$, we obtain
\[
  2d+4=2\left(\binom{17}{8}+17\right)=48654,
\]
which yields $d=24325$. As was shown in~\cite{JTZ}, any Bier sphere
has a starshaped realization. Thus, it remains to establish
nonpolytopality of $\Bier(K_{17,8})$.

As $\H$ ranges over all subfamilies of $\binom{[17]}{8}$, the
complexes $K_\H=\{S\subseteq[17]\mid |S|<8\}\sqcup\H$ range over
all simplicial complexes $K$ satisfying
\[
  \binom{[17]}{\leq 7}\subseteq K\subseteq\binom{[17]}{\leq 8}.
\]
It follows from the counting argument in~\cite[\S5.6]{Matousek}
that there are at least $A=2^{\binom{17}{8}}/34!$ pairwise distinct
combinatorial types of Bier spheres in the set
\begin{equation}\label{eq:bierlinks}
  \left\{\Bier(K_\H)\mid\H\subseteq\binom{[17]}{8}\right\}
  =
  \left\{\link_{\Bier(K_{17,8})}(F_\H)
    \mid\H\subseteq\binom{[17]}{8}\right\},
\end{equation}
where the equality was proved in Lemma~\ref{lem:link}.

By~\cite{GP} and~\cite{Matousek},
the number of combinatorial types of polytopal $(m-2)$-spheres
with $2m$ vertices is no larger than $2^{4m^3}$. For $m=17$,
this upper bound is $B=2^{4\cdot17^3}=2^{19652}$.
Since $\binom{17}{8}=24310$ and $34!<(2^6)^{34}=2^{204}$, it follows
that
\[
  A>2^{24310-204}=2^{24106}>B.
\]
Thus, there exists a nonpolytopal sphere in the set~\eqref{eq:bierlinks}.

Recall that the link of a non-empty face in a simplicial complex is
an iterated vertex-link, and a vertex-link in a polytopal sphere is
itself a polytopal sphere. Therefore, the Bier sphere $\Bier(K_{17,8})$
is nonpolytopal.
\end{proof}

\medskip

Now we turn to the applications of our main result. 

\begin{corollary}
Denote by $C^nK$ the $n$-times iterated cone over a simplicial complex $K$ with $n\geq 0$. Then the infinite family $\{\Bier(C^nK_{17,8})\mid n\geq 0\}$ consists of nonpolytopal Bier spheres.    
\end{corollary}
\begin{proof}
It follows from~\cite[Lemma 3.3(c)]{LZ} that $\Bier(C^nK_{17,8})=\Sigma^n\Bier(K_{17,8})$, the $n$-times iterated suspension over a Bier sphere, which is nonpolytopal due to Theorem~\ref{thm:main}. It remains to observe that any simplicial complex $K$ serves as a vertex-link in its suspension $\Sigma K$.     
\end{proof}

The next statement follows immediately from~\cite[Lemma 1.2(iii)]{BPSZ}. However, for the sake of completeness, we provide a proof below.

\begin{lemma}\label{lem:linkInBierisBier}
Let $K\neq 2^{[m]}$ be a simplicial complex on $[m]$ with $m\geq 2$. If $W\subseteq [m]$ and $W\notin K$,
then for the complement of $W$ in $[m]$ we have an equality
\begin{equation}\label{eq:bier-restriction-link}
\link_{\Bier(K)}\bigl((W^c)'\bigr)
  =\Bier(K|_W)
\end{equation}
of simplicial complexes on $W\sqcup W'$.
\end{lemma}
\begin{proof}
Indeed, $(W^c)'\in K^\vee$ and hence $(W^c)'\in\Bier(K)$. By~\eqref{eq:bier}, only labels in $W\sqcup W'$ can occur in its link. For disjoint
$\sigma,\tau\subseteq W$, adjoining $\sigma\sqcup\tau'$ to $(W^c)'$ gives a
face of $\Bier(K)$ precisely when
\[
  \sigma\in K
  \qquad\text{and}\qquad
  \bigl(W^c\cup\tau\bigr)^c
  =W\setminus\tau\notin K.
\]
Since both $\sigma$ and $\tau$ are subsets of $W$, these are exactly
the conditions for $\sigma\sqcup\tau'\in\Bier(K|_W)$.
\end{proof}

\begin{remark}
Lemma~\ref{lem:link} also follows from~\eqref{eq:bier-restriction-link}
and Alexander duality. More precisely, for any $A\in K$, one has:
\[
  \link_{\Bier(K)}(A)=\Bier(\link_K A),
\]
where we used~\eqref{eq:bier-restriction-link} and Alexander duality: $(K^\vee|_{([m]\setminus A)'})^\vee=\link_K A$ as simplicial complexes on $[m]\setminus A$. Then we have a chain of equal simplicial complexes on $R\sqcup R'$:
$$
\Bier(K_\H)=\Bier(\link_K(A_\H)|_R)=\link_{\Bier(\link_K(A_\H))}((R^c)')=\link_{\Bier(\link_K(A_\H))}((Y\setminus A_\H)')=
$$
$$
=\link_{\link_{\Bier(K)}(A_\H)}((Y\setminus A_\H)')=\link_{\Bier(K)}(A_\H\sqcup(Y\setminus A_\H)')=\link_{\Bier(K)}(F_\H),
$$
where $K=K_{m,r}$ and the first equality follows from~\eqref{eq:bit}.
\end{remark}

Let us call a simplicial complex indecomposable if it is not isomorphic to a join of at least two simplicial complexes different from $\varnothing_{[m]}$, the void complex $\{\varnothing\}$ with $m\geq 1$ ghost vertices. We can identify an infinite family of indecomposable nonpolytopal Bier spheres as follows.

\begin{corollary}
Denote $B_n=\Bier(K_{17,8}\sqcup\varnothing_{[n]})$ for each $n\geq 1$. Then $B_n$ is an indecomposable nonpolytopal Bier sphere of dimension $n+24325$ and is a link of a specified
vertex of $B_{n+1}$ for every $n\geq 1$.
\end{corollary}
\begin{proof}
Denote $K^{(n)}=K\sqcup\varnothing_{[n]}$ for $n\geq 1$. It is easy to see from~\eqref{eq:bier} that if $K$ is not a cone, then  $\Bier(K^{(1)})$ is indecomposable. Since adjoining ghost vertices leaves facets
unchanged, this observation applies at every inductive step. The remaining part of the statement follows by induction on $n$, since, by Lemma~\ref{lem:linkInBierisBier}, we have:
\[
  \link_{B_{n+1}}(\{w'_{n+1}\})=B_n,
\]
where $w_{n+1}$ is the new (ghost) vertex, which is added when we turn from $K^{(n)}$ to $K^{(n+1)}$.
\end{proof}

Applying the suspension construction of Corollary~2.4 to the family
of Corollary~2.6, with $B_0=\Bier(K_{17,8})$, gives at least
$D-24325+1$ combinatorial types of nonpolytopal Bier
$D$-spheres for every $D\ge24325$, since the spheres
$\Sigma^{D-24325-n}B_n$, $0\le n\le D-24325$, have pairwise
distinct vertex counts $2D+4-n$.

Finally, we discuss an application of our results in toric geometry~\cite{CLS} and toric topology~\cite{TT}. In~\cite[Construction 3.1]{LTZ}, a canonical complete regular fan $\Sigma_K$ in $\R^{m-1}$ was associated with each simplicial complex $K\neq\Delta_{[m]}$ on $[m]$ with $m\geq 2$. Applications of this construction included establishing the new way to address the problem of finding a nonsingular complete toric variety (or, toric manifold), which is not a quasitoric manifold~\cite[Problem 6.26]{BP04}. This problem was solved in~\cite{Suyama} by resolution of singularities in a toric variety corresponding to the Barnette sphere. We obtain an infinite family of explicitly defined examples as follows. 

\begin{corollary}
Denote by $\sK_n=C^nK_{17,8}$ for each $n\geq 0$. Let $X_n$ be the canonical toric manifold of $\sK_n$, i.e. the toric variety associated with the canonical fan $\Sigma_n$ of $\sK_n$. Then $X_n$ is not a quasitoric manifold for all $n\geq 0$.    
\end{corollary}
\begin{proof}
An immediate consequence of Theorem~\ref{thm:main} and~\cite[Theorem 3.3, Proposition 4.5]{LTZ}.    
\end{proof}

The proof of Theorem~\ref{thm:main} shows that at least one of the
links in~\eqref{eq:bierlinks} is a nonpolytopal Bier sphere of
dimension $15$ with $34$ vertices. By~\cite[Theorem~1.4]{HY}, every
nonpolytopal Bier sphere has at least $13$ vertices.

\begin{problem}
Determine the minimum dimension of a nonpolytopal Bier sphere and
the minimum number of vertices of such a sphere. Give an explicit
example attaining each minimum.
\end{problem}


\begin{thebibliography}{9}


\bibitem{BilleraNevo}
L.~J. Billera and E.~Nevo,
Nonpolytopal nonsimplicial lattice spheres with nonnegative toric
\(g\)-vector,
\emph{Discrete Comput. Geom.} \textbf{48} (2012), 1048--1057.
\href{https://doi.org/10.1007/s00454-012-9449-x}{doi:10.1007/s00454-012-9449-x}.

\bibitem{BPSZ}
A.~Bj\"orner, A.~Paffenholz, J.~Sj\"ostrand, and G.~M.~Ziegler,
\emph{Bier spheres and posets}, Discrete Comput. Geom. \textbf{34}
(2005), 71--86. \href{https://arxiv.org/abs/math/0311356}{arXiv:math/0311356}.

\bibitem{BP04}
V. M. Buchstaber, T. E. Panov. \emph{Torus Actions in Topology and Combinatorics}
(in Russian). MCCME, Moscow, 2004.

\bibitem{TT}
V. M. Buchstaber, T. E. Panov. \emph{Toric Topology}, Mathematical Surveys and Monographs {\bf{204}}, American Mathematical Society, Providence, RI, 2015.

\bibitem{CLS}
D. A. Cox, J. B. Little, H. K. Schenck. \emph{Toric varieties}, Graduate Studies in
Mathematics {\bf{124}}, American Mathematical Society, Providence, RI, 2011.

\bibitem{GP}
J.~E.~Goodman and R.~Pollack, \emph{Upper bounds for configurations
and polytopes in $\R^d$}, Discrete Comput. Geometry, {\bf{1}} (1986), 219--227.

\bibitem{HK}
I. Heudtlass, L. Katth\"an, \emph{Algebraic properties of Bier spheres}, Le Mathematiche, vol. LXVII (2012), 91-101.

\bibitem{HY}
T.~Holleben and Y.~Yang, \emph{Polytopal Bier spheres and nonrealizable
central symmetries}, preprint (2026).
\href{https://arxiv.org/abs/2608.07233}{arXiv:2608.07233}.

\bibitem{JTZ}
F.~D.~Jevti\'c, M.~Timotijevi\'c, and R.~T.~\v{Z}ivaljevi\'c,
\emph{Polytopal Bier spheres and Kantorovich--Rubinstein polytopes of
weighted cycles}, Discrete Comput. Geom. \textbf{65} (2021), 1275--1286.
\href{https://arxiv.org/abs/1812.00397}{arXiv:1812.00397}.

\bibitem{Zivaljevic21}
F. D. Jevti\'c, R. T. \v{Z}ivaljevi\'c, \emph{Bier spheres of extremal volume and generalized permutohedra}, Appl. Anal. Disc. Math. {\bf{17}}(1) (2023), 101--119; arXiv:2108.00618.

\bibitem{LTZ}
I.~Limonchenko, M.~Timotijevi\'c, and R.~\v{Z}ivaljevi\'c,
\emph{On a class of toric manifolds arising from simplicial complexes},
preprint (2025), revised 2026.
\href{https://arxiv.org/abs/2506.13547}{arXiv:2506.13547}.

\bibitem{LV2026}
I. Limonchenko and A. Vavpeti\v{c}, \emph{Neighborly Murai spheres and the Simplicial Steinitz Problem}, preprint (2026); arXiv:2606.02513, 2026.

\bibitem{LVChromatic}
I.~Limonchenko and A.~Vavpeti\v{c},
\emph{Chromatic numbers, Buchstaber numbers and chordality of Bier spheres},
Discrete Math. \textbf{349} (2026), no.~9, article~115189.
\href{https://doi.org/10.1016/j.disc.2026.115189}{doi:10.1016/j.disc.2026.115189}.

\bibitem{LVMurai}
I.~Limonchenko and A.~Vavpeti\v{c},
\emph{On the combinatorics of Murai spheres and its applications},
preprint, 2026.
\href{https://arxiv.org/abs/2602.11352}{arXiv:2602.11352}.

\bibitem{LS}
I.~Yu.~Limonchenko and M.~A.~Sergeev,
\emph{Bier spheres and toric topology},
Proc. Steklov Inst. Math. \textbf{326} (2024), 252--268.
\href{https://doi.org/10.1134/S0081543824040114}{doi:10.1134/S0081543824040114}.
\href{https://arxiv.org/pdf/2406.03597\#page=15}{arXiv:2406.03597}.

\bibitem{LZ}
I.~Limonchenko and R.~\v{Z}ivaljevi\'c,
\emph{Bier spheres, Nevo--Petersen conjecture and polyhedral products},
Results Math. \textbf{81} (2026), article~6.
\href{https://doi.org/10.1007/s00025-025-02561-9}{doi:10.1007/s00025-025-02561-9}.

\bibitem{dL}
M. de Longueville, \emph{Bier spheres and barycentric subdivision}, J. Comb. Th., Series A {\bf{105}} (2004), 355--357.

\bibitem{Matousek}
J.~Matou\v{s}ek, \emph{Using the Borsuk--Ulam Theorem:
Lectures on Topological Methods in Combinatorics and Geometry},
Universitext, Springer, (2008).

\bibitem{Murai}
S.~Murai, \emph{Spheres arising from multicomplexes}, J. Combin. Theory Ser. A \textbf{118} (2011), no.~8, 2167--2184. \MR{2834171}

\bibitem{Suyama}
Y. Suyama, \emph{Examples of toric manifolds which are not quasitoric manifolds}, Alg. Geom.
Topol. {\bf{14}} (2014), 3097--3106.

\bibitem{TZJ} M.~Timotijevi{\'{c}}, R.~T. {\v{Z}}ivaljevi{\'{c}}, and F.~D. Jevti{\'{c}}, \emph{Polytopality of simple games}, Exp. Math. {\bf{34}}:3 (2025), 432--445.

\end{thebibliography}
\end{document}